\documentclass[a4paper,12pt]{article}
\usepackage{amsmath,amsthm,amssymb,amsfonts}
\usepackage{bbm,bm}
\usepackage{latexsym}
\usepackage{mathrsfs}
\usepackage{threeparttable}
\usepackage{tabularx}
\usepackage{booktabs}
\usepackage{graphicx}
\usepackage{epstopdf}
\usepackage{color}
\usepackage{indentfirst}
\usepackage{mathrsfs}
\usepackage{geometry}
\usepackage{caption}
\usepackage{lineno}
\usepackage{cleveref}
\usepackage{abstract}
\usepackage{enumerate,mdwlist}
\usepackage{cases}
\usepackage{subfigure}
\usepackage{makecell}
\usepackage{amsmath}
\usepackage{authblk}
\usepackage[numbers,sort&compress]{natbib}

\theoremstyle{plain}
\newtheorem{The}{Theorem}[section]    
\newtheorem{Lem}[The]{Lemma}
\newtheorem{Cor}[The]{Corollary}

\newtheorem{Rem}[The]{Remark}

\newtheorem{conjecture}[The]{Conjecture}
\newtheorem*{conjecture*}{Conjecture}

\theoremstyle{definition}

\numberwithin{equation}{section} 

\makeatletter

\newcommand{\Rmnum}[1]{\expandafter\@slowromancap\romannumeral #1@}
\makeatother
\title{Edge-Isoperimetric Extremizers and Minimum Extra Edge-Cuts in the Hypercube}

\author[1]{Lina Ba}
\author[2]{Weihua Yang\thanks{Corresponding author.}}
\author[3]{Mingzu Zhang}

\affil[1]{\small School of Finance and Mathematics, Huainan Normal University, Huainan, Anhui 232038, China}
\affil[2]{\small Department of Mathematics, Taiyuan University of Technology, Taiyuan, Shanxi 030024, China}
\affil[3]{\small School of Computer Science and Finance and Technology, Xinjiang University, Urumqi, Xinjiang, 830046, China}

\date{\small E-mail: \texttt{yangweihua@tyut.edu.cn}}

\begin{document}

\maketitle
\begin{abstract}

The edge-isoperimetric problem on the \(n\)-dimensional hypercube \(Q_n\) is a central topic in extremal combinatorics. Moreover, minimum extra edge-cuts are also a related problem. This paper investigates the structure of minimum \(m\)-extra edge-cuts in the \(n\)-dimensional hypercube \(Q_n\). We characterize the extremal sets of size no more than $2^{[\frac{n}2]}$. This addresses the conjecture posed in [H. Li, W. Yang, Bounding the size of the subgraph induced by $m$ vertices and extra edge-connectivity of hypercubes, Discrete Appl. Math. 161 (2013) 2753-2757.]. The work also strengthens some results in [D. Ellis, I. Leader, An isoperimetric inequality for antipodal subsets of the discrete cube, European J. Combin. 70 (2018) 149-154.].


\vskip 0.1in


    \vskip 0.1 in


    \medskip
\end{abstract}

\section{Introduction}

An $n$-dimensional hypercube is an undirected graph $Q_n=(V,E)$ with
$|V|=2^n$  and $|E|=n2^{n-1}$. Each vertex can be represented by an
$n$-bit binary string. There is an edge between two vertices
whenever their binary string representations differ in exactly one
bit position. An $n$-dimensional hypercube may be decomposed as $Q_n=D_0\oplus D_1$, where $D_0$ and $D_1$ are the two $(n-1)$-dimensional subcubes induced by the vertices whose $i$-th coordinate is 0 and 1, respectively.
For a vertex subset \(X \) of \(Q_n\), let \(e(X)\) be the number of edges induced by \(X\) and \(\partial X\) be the set of boundary edges. We write \(|\partial X|\) for the cardinality of this boundary.  We denote by \(ex_m(Q_n)\) twice the maximum number of edges of the subgraph induced by $m$ vertices in $Q_n$, i.e., $ex_m(Q_n)=\max\{2e(X): X\subset V(Q_n) \text{ and } |X|=m \}$.
 Li and Yang determined the
maximum size of an induced subgraph of a vertex set with a given
size \cite{LiYang}.

Isoperimetric inequalities are of ancient interest in mathematics. In general, an isoperimetric inequality gives a lower bound on the `boundary size' of a set of a given `size', where the exact meaning of these words varies according to the problem. Then, determining the maximum/minimum `boundary size' becomes a meaningful topic for different graph families. The  \(n\)-dimensional hypercube \(Q_n\) is a class that has attracted considerable attention from researchers.

Let \(L_m^n\) be the initial segment of size \(m\) in the lexicographic order on \(\{0,1\}^n\), consisting of the first \(m\) smallest elements of \(\{0,1\}^n\), and let \(wt(j)\) be the Hamming weight of the integer \(j\). We set \(G_1=Q_n[L_m^n]\). Harper \cite{Harper}, Lindsey \cite{Lindsey}, Bernstein \cite{Bernstein} and Hart\cite{Hart} state that, among all subsets of size \(m\), the minimum edge boundary is attained by \(L_m^n\). Then the maximum number of induced edges is also attained by \(G_1\), yielding \(ex_m(Q_n)=2e(G_1)\). Furthermore, the equality cases of the edge-isoperimetric inequality are, up to automorphisms of \(Q_n\), precisely the lexicographic initial segments; see Ellis, Keller, and Lifshitz [3]. In particular, when \(m\) is a power of two, the extremal sets are precisely subcubes.

Let $m=\sum\limits_{i=0}^{s}2^{t_i}$ be the
decomposition of $m$ such that $t_0=\log_{2}{m},$ and
$t_i=[\log_2({m-\sum\limits_{m=0}^{i-1}2^{t_m}})]$ for $i\geq 1$. Li and Yang gave an explicit formula of $ex_m$ as follows.

\begin{The}\emph{\cite{LiYang}}\label{thm1}
Let $X$ be a vertex subset of $Q_n$ with size $m$. Then
$ex_m=\sum\limits_{i=0}^{s}t_i2^{t_i}+\sum\limits_{i=0}^{s}2\cdot
i\cdot 2^{t_i}$.
\end{The}

The edge-isoperimetric profile of \(Q_n\) is given by:
\[
\xi_m(Q_n) = \min\{|\partial X| : X \subseteq V(Q_n), |X| = m\} = nm- ex_m(Q_n).
\]

For a connected graph $G$, an edge  set $F$ is called an {\em
edge-cut}  of $G$ if $G-F$ is disconnected. A {\em $m$-extra
edge-cut} of $G$ is an edge-cut $F$ of $G$ such that every component
of $G-F$ has at least $m$ vertices. The cardinality of the minimum
$m$-extra edge-cut of $G$ is the {\em $m$-extra edge-connectivity}
of $G$, denoted by $\lambda_m(G)$. A minimum $m$-extra edge-cut of
$G$ is abbreviated as a $\lambda_m$-cut of $G$.
 Li and Yang \cite{LiYang} established that the \(m\)-extra edge-connectivity coincides with this isoperimetric minimum:
\begin{equation}
\lambda_m(Q_n) = \xi_m(Q_n) = nm - ex_m,~~n\geq 6 \text{ and }m\leq 2^{[\frac{n}{2}]}\tag{1.1}
\end{equation}

It is not difficult to see that if  $F$ is an edge-cut with size no
more than $nm-ex_m$ for $m\leq 2^{[\frac{n}2]}$, then $Q_n-F$ has
two components such that the smaller one is of at most $m$ vertices.
Thus Li and Yang posed the following conjecture.

\begin{conjecture}\label{conjecture}
Let $F$ be a $\lambda_m$-cut for $m\leq 2^{[\frac{n}2]}$. Then the
smaller component of $Q_n-F$ is isomorphic to \(G_1\).
\end{conjecture}

 Latifi et al. in \cite{Latifi} proved that if $H$ is
a subgraph of $Q_n$ such that $|V(H)|=2^k,|E(H)|=k2^{k-1}$, then $H$
is isomorphic to $Q_k$. This implies the following.

\begin{Cor}\emph{\cite{LiYang,Ellis2}}
Let $F$ be a $\lambda_m$-cut for $m= 2^{k},k\leq [\frac{n}2]$. Then
the smaller component of $Q_n-F$ is isomorphic to $Q_k$.
\end{Cor}

For each \(j < m\), the vertex \(j\) in \(G_1\) has exactly \(wt(j)\) neighbors that are smaller than \(j\) (obtained by flipping any of the $1$-coordinates to $0$), all of which belong to \(L^n_m\). Therefore, \( e(G_1) = \sum_{j=0}^{m-1} wt(j)\). This yields: \(\xi_m(Q_n) = nm - 2\sum_{j=0}^{m-1} wt(j).\)
Then, we obtain the key identity:
\begin{equation}
\xi_{m+1}(Q_n) - \xi_m(Q_n) = n - 2wt(m). \tag{1.2}
\end{equation}






To analyze (1.2), suppose \(m \le 2^h\). Then the binary expansion of \(m\) has at most \(h+1\) bits, so \(wt(m) \le h\).
For \(n = 2h+1\), we have \(wt(m) \le h < n\), meaning \(\xi_{m+1}(Q_n) - \xi_m(Q_n)\geq 1 > 0\). Then, \(\xi_m(Q_n)\) is strictly increasing.
For \(n = 2h\), we have \(n - 2wt(m) \ge 0\). The difference is zero if and only if \(wt(m) = h\). The smallest integer with Hamming weight \(h\) is \(m = 2^h - 1\). Consequently, the profile has a unique flat step from \(m = 2^h - 1\) to \(m = 2^h\) in even dimensions, giving \(\xi_{2^h - 1}(Q_n) = \xi_{2^h}(Q_n)\). This single flat step is the algebraic origin of the counterexample to Conjecture~\ref{conjecture}.

\begin{Cor}
For every integer \(k \ge 3\), let \(n = 2k\) and \(m = 2^k - 1\). Then there exists a \(\lambda_m\)-cut of \(Q_{2k}\) whose smaller component is \(Q_{k}\), which is not isomorphic to \(G_1\).
\end{Cor}

\begin{proof}
Let \(Q_k\) be a \(k\)-dimensional subcube of \(Q_{2k}\) and \(F=\partial Q_k\). Without loss of generality, assume \(Q_k\) consists of all binary strings whose last \(k\) coordinates are \(0\). We have \(|F| = |\partial Q_k| = k \cdot 2^k.\)
Any vertex outside \(Q_k\) has at least one non-zero coordinate among its last \(k\) positions. Keeping one such coordinate fixed at 1 and flipping all other coordinates to 1 yields a path in the complement to the all-ones vertex. This gives a path in the complement to the all-ones vertex. Then \(Q_{2k} - Q_k\) is connected. Thus, \(Q_{2k} - F\) has exactly two connected components, \(Q_k\) and \(Q_{2k} - Q_k\). Their orders are \(2^k\) and \(2^{2k} - 2^k\), respectively. Since \(k \ge 3\), both components contain at least \(2^k - 1 = m\) vertices. Hence, \(F\) is an \(m\)-extra edge-cut.

Recall from (1.1) that the theoretical minimum is given by \(\lambda_m(Q_{2k}) = \xi_{m}(Q_{2k})\), which is realized by \(G_1\). Since \(m = 2^k-1\), \(G_1\) is formed by taking a \(k\)-dimensional subcube and removing exactly one vertex. Then \(e(G_1) = k \cdot 2^{k-1} - k\) and \(ex_m = 2e(G_1) = k \cdot 2^k - 2k\). By evaluating (1.1), we obtain:
\[
\lambda_m(Q_{2k})=\xi_m(Q_{2k})=2km-ex_m = 2k(2^k-1) - (k \cdot 2^k - 2k) = k \cdot 2^k=|F|.
\]
Thus, \(F\) is a \(\lambda_m\)-cut of \(Q_{n}\).
By comparing the vertices of \(Q_k\) and \(G_1\), we conclude that \(Q_k\) is not isomorphic to \(G_1\).
\end{proof}

\begin{Rem} \emph{The \(k\)-dimensional subcube in the counterexample reflects a genuine structural transition. In the context of \(m\)-extra edge-cuts, when the parameter reaches the even-dimensional plateau \(m=2^k-1\), an additional extremal configuration appears: besides the punctured subcube \(G_1\), a complete \(k\)-dimensional subcube attains the same boundary value. This shows that subcubes play a natural role as extremal configurations at power-of-two boundaries.}
\end{Rem}


In the next section, we combine the equality characterization of the edge-isoperimetric theorem with the flat-step phenomenon to establish an exact necessary and sufficient condition: for \(5\le m\le 2^{[\frac{n}2]}\), the equality \(|\partial X|=\lambda_m(Q_n)\) holds if and only if either \(X\) is an automorphic image of \(G_1=Q_n[L_m^n]\), or \(n=2h\), \(m=2^h-1\), and \(X\) is an \(h\)-dimensional subcube of size \(m+1\). Moreover, we prove that every minimum \(m\)-extra edge-cut partitions \(Q_n\) into exactly two connected components, with its smaller component being one of these classified extremizers.

\section{Corrected Classification}

The full corrected classification is given in Theorem~2.2. To establish it, we first need the following lemma.

\begin{Lem}
For every subset \(X \subseteq V(Q_n)\) with \(|X| = r>0\), we have
\(
|\partial X| \ge r\log_2\left(\frac{2^n}{r}\right).
\)
\end{Lem}

\begin{proof}
We argue by induction on \(n\). The assertion is trivial for \(n=1\). Since \(Q_n=D_0\oplus D_1\), we set \(X_i = X \cap D_i\) for \(i \in \{0,1\}\). Assume \(|X_0|=a , |X_1|=b, a\ge b\) and \(r = a+b\). The edges crossing between \(D_0\) and \(D_1\) form a perfect matching, so at least \(a-b\) of them have exactly one endpoint in \(X\). Thus, by the induction hypothesis,
\[
|\partial X| \ge a \log_2\left(\frac{2^{n-1}}{a}\right) + b \log_2\left(\frac{2^{n-1}}{b}\right) + (a-b).
\]
Let \(p =\frac{b}{r} \in [0, \frac{1}{2}]\). Writing \(H_2(p) = -p \log_2 p - (1-p) \log_2(1-p)\) for the binary entropy function, the right-hand side simplifies to
\[
r \log_2\left(\frac{2^n}{r}\right) + r(H_2(p) - 2p).
\]
Since \(H_2(p)\) is concave on \([0,1]\) with \(H_2(0)=0\) and \(H_2(\frac{1}{2})=1\), it lies above the chord joining these two points, meaning \(H_2(p) \ge 2p\) for \(p \in [0,\frac{1}{2}]\). This proves the inequality. The cases \(a=0\) or \(b=0\) follow by continuity.
\end{proof}

Let \(F\) be a \(\lambda_m\)-cut of \(Q_n\). By definition, every connected component of  \(Q_n - F\) contains at least \(m\) vertices. Let \(X\) be a smallest component
of \(Q_n - F\). Then \(|X|\ge m.\)
Every edge in the edge boundary \(\partial X\) must belong to \(F\).
Removing \(\partial X\), $X$ is a connected component and remaining components in \(Q_n - X\) are unions of the other components of \(Q_n - F\).
Since each such component has at least \(m\) vertices, their unions also have at least \(m\) vertices. Thus, \(\partial X\) is an \(m\)-extra edge-cut, which implies:
\[
\lambda_m(Q_n) \le |\partial X| \le |F| = \lambda_m(Q_n).
\]
Consequently, \(|\partial X| = \lambda_m(Q_n)\) and \(F = \partial X\).

\begin{The}
Let \(n \ge 6\), \(h = \lfloor \frac{n}{2} \rfloor\) and \(M = 2^h\). Suppose \(X \subseteq V(Q_n)\) satisfies \(m \le |X| \le 2^{n-1}\) and  \(|\partial X| = \lambda_m(Q_n)\)
for \(5 \le m \le M\). Then exactly one of the following holds:
\begin{enumerate}
    \item[$(i)$] \(|X| = m\) and \(X\) is an automorphic image of \(G_1\);
    \item[$(ii)$] \(n = 2h\), \(m = M-1\), \(|X| = M\) and \(X\) is an \(h\)-dimensional subcube.
\end{enumerate}
\end{The}

\begin{proof}
Since \(|\partial X| = \lambda_m(Q_n) = \xi_m(Q_n)\),
\(\xi_{|X|} (Q_n) \le \xi_m(Q_n).\)
Let \(|X|=r\).  Suppose \(r > M\). By Lemma 2.1, we have \( \xi_r(Q_n)\ge r \log_2(\frac{2^n}{r})\). Consider the continuous function \(g(x) = x \log_2(\frac{2^n}{x}) = x(n - \log_2 x)\).
We first evaluate \(g(x)\) at the endpoints of the interval \([M, 2^{n-1}]\). Since \(M = 2^h\), we have:
\[
g(M) = 2^h \log_2\left(\frac{2^n}{2^h}\right) = 2^h(n-h).
\]
Recall that the boundary of an \(h\)-dimensional subcube is \((n-h)2^h\), so \(g(M) = \xi_M (Q_n)\).
For \(x = 2^{n-1}\),
\[
g(2^{n-1}) = 2^{n-1} \log_2\left(\frac{2^n}{2^{n-1}}\right) = 2^{n-1}.
\]
To compare these two values, let \(d = n-h = \lceil \frac{n}{2} \rceil\). Since \(n \ge 6\), we have \(d \ge 3\). Note that \(2^{n-1} = 2^{d-1} \cdot 2^h\) and \(g(M) = d \cdot 2^h\). Because \(2^{d-1} > d\) for all integers \(d \ge 3\), it strictly follows that:
\[
g(2^{n-1}) =2^{n-1}= 2^{d-1}2^h > d \cdot 2^h=(n-h)2^h = g(M).
\]

Next, we verify the concavity. Since \(g'(x) = n - \log_2 x - \frac{1}{\ln 2}\) and
\[
g''(x) = -\frac{1}{x \ln 2} < 0, \quad \text{for all } x > 0,
\]
then \(g(x)\) is strictly concave on \([M, 2^{n-1}]\). For any strictly concave function, the value at an interior point \(r \in (M, 2^{n-1})\) is strictly bounded below by the linear interpolation of its endpoints. Since \(g(2^{n-1}) > g(M)\), it follows that for all \(r \in (M, 2^{n-1}]\), we have:
\[
\xi_r(Q_n) \ge g(r) > g(M) = \xi_M(Q_n).
\]
Finally, since \(m \le M\), the monotonicity of the profile on \([0, M]\) guarantees \(\xi_M(Q_n) \ge \xi_m(Q_n)\). Combining these inequalities yields \(\xi_r(Q_n) > \xi_m(Q_n)\), which strictly contradicts the initial deduction \(\xi_r(Q_n)\le \xi_m(Q_n)\). Hence, we must have \(r \le M\).

On the interval \(0 \le r \le M\), the identity (1.2) shows that \(\xi_r(Q_n)\) is strictly increasing when \(n\) is odd. When \(n\) is even, it is nondecreasing with a unique flat step from \(M-1\) to \(M\). Since \(r \ge m\) and \(\xi_r(Q_n) \le \xi_m(Q_n)\), we must have \(r = m\), except possibly when \(n = 2h\), \(m = M-1\) and \(r = M\).

If \(r = m\), then \(|\partial X| = \xi_m(Q_n)= \xi_r(Q_n)\). By the equality characterization of the edge-isoperimetric theorem, \(X\) must be an automorphic image of \(G_1\). This yields case $(i)$.

If \(n = 2h\), \(m = M-1\) and \(r = M\), then \(|\partial X| = \xi_r(Q_n)= \xi_M(Q_n)  \). Since \(Q_n[L^n_M]\) is an \(h\)-dimensional subcube, the equality characterization implies that \(X\) must be an automorphic image of an \(h\)-dimensional subcube. This yields case $(ii)$.
\end{proof}

We completely classified the extremal sets that attain the minimum edge boundary \(\lambda_m(Q_n)\). Further, we translate this vertex-set classification into a structural theorem for the minimum \(m\)-extra edge-cuts themselves. We demonstrate that any minimum cut partitions the hypercube into exactly two connected components, and the smaller component must be one of the classified extremizers.

\begin{Lem}
For \(n \ge 6\) and \(5 \le m \le 2^{\lfloor \frac{n}{2} \rfloor}\). If \(F\) is a \(\lambda_m\)-cut of \(Q_n\) and \(C\) is a smallest component of \(Q_n-F\), then \(Q_n - C\) is connected.
\end{Lem}

\begin{proof}
By Theorem 2.2, \(C\) must be either an automorphic image of \(G_1\), or an \(h\)-dimensional subcube for \(n=2h\) and \(m=2^h-1\). We consider these two cases separately.

\textbf{Case 1}: Suppose \(C\) is an automorphic image of \(G_1\). Without loss of generality, we may assume \(V(C)=L_m^n = \{0, 1, \dots, m-1\}\) under the binary-integer order. \(Q_n - C\) consists of all binary strings representing integers \(v \ge m\). For any vertex \(v \in Q_n - C\), changing any \(0\)-coordinate to \(1\) yields an integer strictly greater than \(v\), which thus remains in \(Q_n -C\). By repeatedly flipping \(0\)-coordinates to \(1\), one can always reach the all-ones vector. Hence, there is a path within \(Q_n - C\) from any vertex to the all-ones vector, implying \(Q_n - C\) is connected.

\textbf{Case 2}: Suppose \(C\) is an \(h\)-dimensional subcube. By applying a cube automorphism, we may assume \(C\) consists of all binary strings whose last \(h\) coordinates are \(0\). Any vertex \(v \notin C\) has at least one non-zero coordinate among its last \(h\) positions. By keeping one such coordinate fixed at \(1\) and sequentially changing all other coordinates to \(1\), we obtain a path entirely outside \(C\) that leads to the all-ones vector. Thus, \(Q_n - C\) is connected.
\end{proof}

Since \(Q_n - C\) is connected in both cases, \(Q_n - F\) consists of exactly two connected components: \(C\) and \(Q_n - C\). Combining this with the classification in Theorem 2.2, we obtain the structural theorem for minimum cuts:

\begin{The}
Assume  \(n \ge 6\) and \(5 \le m \le 2^{ [\frac{n}2]}\).  Let \(F\) be a \(\lambda_m\)-cut of \(Q_n\) and  \(C\) be a smallest component of \(Q_n - F\). Then  \(Q_n - F\) has exactly two connected components \(C\) and \(Q_n - C\), and \(C\) is isomorphic to either \(G_1\) or an \(h\)-dimensional subcube of size \(m+1\), which occurs only if \(n = 2h\) and \(m = 2^h - 1\).
\end{The}



\begin{Rem}
\emph{Theorems 2.2 and 2.4 imply that, for \(5 \le m \le 2^{\lfloor \frac{n}2 \rfloor}\), we characterize the \(m\)-vertex subgraphs that have the smallest possible edge boundary in the edge-isoperimetric problem. For comparison, Ellis and Leader [2] established a sharp edge-isoperimetric inequality for antipodal families in the discrete cube. In particular, among antipodal families of size \(2^k\), the minimum edge boundary is attained by the union of two antipodal \((k-1)\)-dimensional subcubes. Their result concerns extremal configurations under an antipodality constraint, whereas our results classify the extremal sets arising from minimum \(m\)-extra edge-cuts without imposing antipodality.}
\end{Rem}
\section{Conclusion}

In this note, we turn the previous boundary inequality and numerical identity into a complete equality characterization for minimum \(m\)-extra edge-cuts in \(Q_n\). The key is a unique flat step in the edge-isoperimetric profile in even dimensions, which explains exactly why Li--Yang's Conjecture fails. Combining this flat-step analysis with Harper--Lindsey equality theorem, we obtain a complete description of  extremal sets (for the edge-isoperimetric equality) and the smallest components of every minimum extra edge-cut.

\section*{AI disclosure}
 During the preparation of this work, the authors used ChatGPT only for language polishing. The authors reviewed and edited the content as needed and take full responsibility for the content of the publication.


\section*{Acknowledgement}
The Natural Science Research Foundation of Colleges and Universities of Anhui Province (No. 2025AHGXZK30279).


\begin{thebibliography}{99}
\bibitem{Bernstein} A.J. Bernstein, Maximally connected arrays on the n-cube, SIAM J. Appl. Math. 15 (1967) 1485-1489.

\bibitem{Ellis3} D. Ellis, I. Leader, An isoperimetric inequality for antipodal subsets of the discrete cube, European J. Combin. 70 (2018) 149-154.

\bibitem{Ellis2} D. Ellis, N. Keller, N. Lifshitz, On the structure of subsets of the discrete cube with small edge boundary, Discrete Anal. 9 (2018) 1-29.

\bibitem{Harper}L.H. Harper, Optimal assignments of numbers to vertices, J. Soc. Ind. Appl. Math. 12 (1) (1964) 131-135.

\bibitem{Hart}S. Hart, A note on the edges of the n-cube, Discrete Math. 14 (1976) 157-163.

\bibitem{Latifi} S. Latifi, M. Hegde, M. Naraghi-Pour, Conditional connectivity measures for large multiprocessor systems, IEEE Trans. Comput. 43 (1994) 218-222.

\bibitem{LiYang} H. Li, W. Yang, Bounding the size of the subgraph induced by m vertices and extra edge-connectivity of hypercubes, Discrete Appl. Math. 161 (2013) 2753-2757.

\bibitem{Lindsey}J.H. Lindsey, Assignment of numbers to vertices, Amer. Math. Monthly 71 (1964) 508-516.

\end{thebibliography}
\end{document}